\RequirePackage{iftex}
\ifPDFTeX\pdfoutput=1\fi
\documentclass[11pt,a4paper,reqno]{amsart}
\usepackage[margin=1in]{geometry}
\ifPDFTeX
  \IfFileExists{glyphtounicode.tex}{\input{glyphtounicode}\pdfgentounicode=1}{}
  \usepackage{cmap}
\fi
\usepackage[T1]{fontenc}
\ifPDFTeX\usepackage[utf8]{inputenc}\fi
\usepackage{lmodern,microtype,amsmath,amssymb,amsthm,mathtools}
\usepackage{xcolor}
\usepackage[hypertexnames=false,colorlinks=true,linkcolor=blue!35!black,
  citecolor=blue!35!black,urlcolor=blue!35!black]{hyperref}
\hypersetup{
  pdftitle={Joint Responses and Induced Wishart Orders},
  pdfauthor={Guangqian Zhao},
  pdfkeywords={Wishart distribution, covariance interpolation, determinant inequality, joint response, stochastic order}
}
\numberwithin{equation}{section}
\allowdisplaybreaks[2]
\theoremstyle{plain}
\newtheorem{theorem}{Theorem}[section]
\newtheorem{corollary}[theorem]{Corollary}
\newcommand{\E}{\mathbb E}
\newcommand{\R}{\mathbb R}
\newcommand{\tr}{\operatorname{tr}}
\newcommand{\W}{\mathcal W}
\newcommand{\M}{\mathcal R}
\newtheorem{lemma}[theorem]{Lemma}
\newcommand{\HS}{\mathrm{F}}
\title[Joint responses and induced Wishart orders]{Joint Responses and Induced Wishart Orders}
\author{Guangqian Zhao}
\address{School of Mathematical Sciences, University of Science and
Technology of China, Hefei 230026, China}
\email{zhaoguangqian@mail.ustc.edu.cn}
\date{}
\subjclass[2020]{Primary 60E15; Secondary 15A15, 60B20}
\keywords{Wishart distribution, covariance interpolation, determinant inequality, joint response, stochastic order}
\begin{document}
\begin{abstract}
Fix the shape $\alpha$ and the diagonal scale blocks of a real Wishart matrix. We prove that $\mathbb P_K(D)\le\mathbb P_L(D)$ for every joint lower tail $D$ of determinants of shifted compressions if and only if the cross blocks satisfy $K=cL$ with $|c|\le1$. For $\alpha>1$ the same criterion orders all mixed moments of weighted traces with nonnegative exponents. We use one Gaussian row for lower tails and two moments under exponential tilting for traces. We extend the determinant product inequality proved earlier by Caius Folkerts to arbitrary positive semidefinite shifts under a condition on the three largest block ranks, with equality characterized even for singular scales.
\end{abstract}
\maketitle

\section{Introduction}
Genest, Ouimet and Richards~\cite[Conjecture~3.8 in the preprint]{GOR} asked whether making two groups of Wishart blocks independent decreases the joint lower tails of their determinants. Genest and Ouimet~\cite[Conjecture~1]{GO} asked the analogous question for mixed moments of traces. Which changes in the cross block give these comparisons?

Write $p=m+q$, $m,q\ge1$, and let $*$ denote transpose. We use the convention~\cite{Muirhead}
\[
 W=\begin{pmatrix}U&Z\\ Z^*&V\end{pmatrix}\sim\W_p(\alpha,\Sigma_K),
 \quad \Sigma_K=\begin{pmatrix}A&K\\K^*&B\end{pmatrix}\succeq0,
 \quad \E_K e^{-\tr(HW)}=\det(I+2\Sigma_K H)^{-\alpha/2}
\]
for $H\succeq0$. Fix $A,B$ and $\alpha\in\mathbb N_+\cup(p-1,\infty)$. Let $\mathcal L$ consist of indicators of
\begin{equation}\label{events}
 \bigcap_i\{\det(S_i+E_i^*UE_i)\le s_i\}
 \ \cap\
 \bigcap_j\{\det(T_j+F_j^*VF_j)\le t_j\},
\end{equation}
and $\mathcal T$ of products
\begin{equation}\label{traces}
 \prod_i\{\tr(H_iU)\}^{a_i}\prod_j\{\tr(J_jV)\}^{b_j},\qquad a_i,b_j\ge0 .
\end{equation}
All families are finite. The maps $E_i,F_j$ are arbitrary, $S_i,T_j,H_i,J_j\succeq0$, and $x^0=1$ for $x\ge0$.

\begin{theorem}\label{order}
For $\Sigma_K,\Sigma_L\succeq0$,
\[
 \E_K\Phi\le\E_L\Phi\quad\text{for all }\Phi\in\mathcal L
 \quad\Longleftrightarrow\quad K=cL\quad\text{for some }c\in[-1,1].
\]
For $\alpha>1$ the same equivalence holds with $\mathcal T$ in place of $\mathcal L$.
\end{theorem}

Independence corresponds to $K=0$. The trace bound can fail at $\alpha=1$~\cite[Introduction]{GO}.

\paragraph{Reduction to one parameter.}
Differentiating along $svv^*+uww^*$ and polarizing gives
\begin{equation}\label{moments}
 \E W_{ij}=\alpha\Sigma_{ij},\qquad
 \operatorname{Cov}(W_{ij},W_{kl})=\alpha(\Sigma_{ik}\Sigma_{jl}+\Sigma_{il}\Sigma_{jk}).
\end{equation}
For $S=v^*Uv$ and $T=w^*Vw$, either comparison gives $\E_K ST\le\E_L ST$. Indeed $ST\in\mathcal T$, and for $\mathcal L$ we integrate joint upper tails, ordered like the lower tails by fixed marginals. Since $\operatorname{Cov}_K(S,T)=2\alpha|v^*Kw|^2$, we get $|v^*Kw|\le |v^*Lw|$ for all $v,w$. Thus $Kw\in\R Lw$ even if $Lw=0$. The linear map $Lw\mapsto Kw$ sends each line into itself, hence $K=cL$ with $|c|\le1$.

Reflection gives the same law of $(U,V)$ for $C$ and $-C$. It suffices to show $\E_{tC}\Phi$ is nondecreasing on $[0,1]$. We may assume $\Sigma_C\succ0$ by adding $\varepsilon I$. The coupling $W=\Sigma^{1/2}W_0\Sigma^{1/2}$ with $W_0\sim\W_p(\alpha,I)$ gives convergence of moments since $\tr W_0\sim\chi^2_{p\alpha}$. For lower tails first pass at continuity points of all marginal distributions, then approach thresholds from above.

\section{One row for lower tails}\label{lower}
Fix $\Sigma_C\succ0$. Write $\eta_{\alpha,t}$ for the law of $(U,V)$ at scale $\Sigma_{tC}$ and $l_t$ for the Laplace transform of $\eta_{1,t}$. Differentiating the power $l_t^\alpha$ gives
\begin{equation}\label{transfer}
 \eta_{\alpha,v}-\eta_{\alpha,u}=\alpha\int_u^v\eta_{\alpha-1,t}*\dot\eta_{1,t}\,dt,\qquad 0\le u\le v\le1 ,
\end{equation}
where convolution adds pairs and the dot differentiates the one-row law.

For $\beta=\alpha-1$ the full Wishart law may not exist. We need only the diagonal pair with transform $l_t^\beta$. For integer $\beta$ take $\beta$ independent Gaussian rows (the zero pair if $\beta=0$). For $\beta>p-2$ reserve one coordinate in each block. First take two scalar blocks normalized to unit variances. For correlation $\rho$, $d=1-\rho^2$, $f_j=(1+2ds_j)^{-1}$ and $\gamma>0$,
\[
 l_t^\gamma=\left(\frac{df_1f_2}{1-\rho^2f_1f_2}\right)^{\gamma/2}
 =\sum_{n\ge0}d^{\gamma/2}\frac{(\gamma/2)_n}{n!}\rho^{2n}(f_1f_2)^{\gamma/2+n}.
\]
This is a mixture of pairs of independent gamma variables. The weights sum to one at $s=0$.

For $r=p-2>0$ put the reserved coordinates last and write a row as $(x,xb+z)$ with $x$ independent of $z$. Take a square $X$ with $X^*X\sim\W_r(\beta,\Sigma_x)$, $\Sigma_x=\operatorname{Cov}x$, and independently take $r$ copies of $z$ as the rows of $Y$. Restore the original column order in $[X\ \ Xb+Y]$ and take the diagonal blocks of its Gram matrix. In the reserved positions add an independent scalar pair of shape $\beta-r$ with scale $\operatorname{Cov}z$, obtained by undoing the normalization above. For a block diagonal test the conditional Gaussian transform given $x$ is $ce^{-xKx^*}$ by completing the square, with $K\succeq0$ by boundedness. Since $c$ tests just the squares of $z$, averaging over $X$ gives $c^r\det(I+2\Sigma_x K)^{-\beta/2}c^{\beta-r}=l_t^\beta$. For one block of width $k$ the same construction reserves one coordinate and adds a scaled $\chi^2_{\beta-k+1}$, giving full rank by induction for $\beta>k-1$.

Fixed marginals give tightness, hence weak continuity by the transforms. The row density is differentiable in polynomially weighted $L^1$ by uniform positive definiteness. Thus \eqref{transfer} follows by Laplace uniqueness. Indeed, the coordinates $e^{-v^*Uv}$ for all $v=e_i$ and $v=e_i+e_j$ ($i<j$) embed each cone in a cube and all monomials are Laplace tests. For continuous $f$ the Bernstein polynomials $B_nf(y)=\E f(K/n)$ with independent $K_i\sim\operatorname{Bin}(n,y_i)$ converge uniformly by the variance bound $1/(4n)$ for $K_i/n$. They preserve monotonicity.

\begin{proof}[Proof of Theorem~\ref{order} for $\mathcal L$]
Fix the residual pair in \eqref{transfer}. Each determinant becomes
\begin{equation}\label{adj}
 \det(B_0+ww^*)=\det B_0+w^*\operatorname{adj}(B_0)w
\end{equation}
with fixed $B_0\succeq0$ and $w$ linear in one side of the row. Since $\operatorname{adj}(B_0)\succeq0$, each nonempty constraint bounds a norm of a linear image, hence is a countable intersection of symmetric strips by density of directions.

For finitely many strips $|\xi_i|\le a_i$ with $a_i\ge0$, let $R_t$ be the covariance of the linear forms $\xi_i$. Following Royen~\cite[(2.4)]{Royen}, expand $D_t(s)=\det(I+2R_t\operatorname{diag}s)$ in principal minors.
\begin{equation}\label{minors}
 -\dot D_t(s)=\sum_J c_J(t)\prod_{j\in J}s_j,\qquad
 c_J(t)=-2^{|J|}\partial_t\det R_t[J,J]\ge0.
\end{equation}
Indeed, only the cross block varies, so every mixed principal submatrix has a decreasing Schur complement $B_1-t^2D^*A_1^{-1}D$. Adding $\varepsilon I$ and taking limits covers singular submatrices.

Set $Y_i=e^{-\xi_i^2}$ and let $Y'$ be the coordinatewise product of three independent copies of $Y$. For monomials $y^s=\prod_i y_i^{s_i}$ we have $\E Y^s=D_t(s)^{-1/2}$, so the factor $D_t(s)^{-3/2}$ produced by differentiation is $\E(Y')^s$. Thus for any polynomial $f$,
\begin{equation}\label{strip}
 2\partial_t\E f(Y)=\sum_J c_J(t)\,\E[(\mathcal D_J f)(Y')],\qquad
 \mathcal D_J=\prod_{j\in J}y_j\partial_{y_j}.
\end{equation}
For $f=\prod_i f_i(y_i)$ with nonnegative nondecreasing polynomial factors, each differentiated at most once, the right side is nonnegative. For a strip $Y_i\ge b=e^{-a_i^2}$ take $f_i=B_n\mathbf1_{[b-n^{-1/3},1]}$. By Chebyshev this converges to $\mathbf1_{[b,1]}$ even at $b$. Bounded convergence against the signed row derivative gives the sign for finite intersections and then for decreasing limits. Apply \eqref{transfer}.
\end{proof}

\section{Two moments under a change of measure}\label{diff}
Write $M^{[2]}$ for the matrix of minors of order two indexed by increasing pairs. For $\langle P,D\rangle=\tr(P^*D)$ the gradient on symmetric matrices is $\partial=(\partial_{ij})$, where $\partial_{ij}$ differentiates along $(e_ie_j^*+e_je_i^*)/2$. For $F(U)$ set
\begin{equation}\label{data}
 (R_F)_{ij}=\alpha\partial_{ij}F+2\sum_{a,b}U_{ab}\partial_{ia}\partial_{bj}F,\qquad
 L_F=2\partial^{[2]}F .
\end{equation}
We take minors of commuting derivatives. Define $R_G,L_G$ similarly. The joint response is
\begin{equation}\label{resp}
 \M(F,G)=\langle R_F,CR_GC^*\rangle+2\langle Z^{[2]},L_F C^{[2]}L_G\rangle .
\end{equation}

\begin{lemma}\label{response}
Let $\Sigma_C\succ0$ and let $F,G$ be $C^2$ near the cones, of polynomial growth through order two. For $h(t)=\E_{tC}[F(U)G(V)]$ we have
\begin{equation}\label{ode}
 h''(t)+(\alpha-1)h'(t)/t=4\E_{tC}\M(F,G),\qquad 0<t<1 .
\end{equation}
If $\M\ge0$, then $t^{\alpha-1}h'(t)$ increases from zero since $h$ is even and $C^2$. Thus $h'\ge0$.
\end{lemma}
\begin{proof}
Take $F=e^{-\tr(PU)}$ and $G=e^{-\tr(QV)}$ with $H=\operatorname{diag}(P,Q)\succeq0$. Put
\[
 \Sigma=\Sigma_{tC},\qquad
 S=H(I+2\Sigma H)^{-1}=\begin{pmatrix}A_0&R\\R^*&B_0\end{pmatrix},
 \qquad M=C^*R.
\]
Here $S=H^{1/2}(I+2H^{1/2}\Sigma H^{1/2})^{-1}H^{1/2}\preceq H$ and $h'/h=-2\alpha\tr M$. For $E=\operatorname{diag}(I_m,0)$ we have $[E,H]=0$. Taking upper right blocks in $S'=-2S\Sigma'S$ and $[E,S]=-2S[E,\Sigma]S$ gives
\begin{equation}\label{blocks}
 -R'=2(A_0CB_0+RC^*R),\qquad -R/t=2(A_0CB_0-RC^*R).
\end{equation}
Put $d=\langle A_0,CB_0C^*\rangle$, $x=(\tr M)^2$ and $y=\tr(M^2)$. Pairing \eqref{blocks} with $C$ gives $h''/(4h)=\alpha^2x+\alpha(d+y)$ and $h'/(4th)=\alpha(d-y)$. Thus
\begin{equation}\label{three}
 \frac{h''+(\alpha-1)h'/t}{4h}
 =\alpha^2d+\alpha(x+y)+\alpha(\alpha-1)(x-y).
\end{equation}

Under the tilt $FG/h$, $D=2HWH$ has scale $H-S$. Since $2S\Sigma H=H-S$, for $J\succeq0$
\[
 \E_{\rm tilt} e^{-\tr(JD)}
 =\left(\frac{\det(I+2\Sigma H+4\Sigma HJH)}{\det(I+2\Sigma H)}\right)^{-\alpha/2}
 =\det(I+2(H-S)J)^{-\alpha/2}.
\]
By \eqref{data} and Cauchy--Binet,
\[
 \frac{\M(F,G)}{FG}
 =\langle D_{11}-\alpha P,C(D_{22}-\alpha Q)C^*\rangle
   +2\tr\big((C^*D_{12})^{[2]}\big).
\]
The tilted means in the first pairing are $-\alpha A_0$ and $-\alpha B_0$, giving $\alpha^2d$. The cross block of $H-S$ is $-R$, so \eqref{moments} gives $\operatorname{Cov}_{\rm tilt}((D_{11})_{ij},(D_{22})_{kl})=\alpha(R_{ik}R_{jl}+R_{il}R_{jk})$. Contracting with $C_{ik}C_{jl}$ gives $\alpha(x+y)$. Subtracting the two products in each minor gives
\[
 \E_{\rm tilt}D_{12}^{[2]}=\alpha(\alpha-1)R^{[2]},\qquad
 2\tr(M^{[2]})=x-y.
\]
The second pairing contributes $\alpha(\alpha-1)(x-y)$, proving \eqref{ode} by \eqref{three}.

For general tests first cut off radially. A smooth cutoff supported in the given neighborhood and equal to one near the remaining compact part of the cone allows extension by zero. The inverse cube coordinates of Section~\ref{lower} are linear in $-\log y_i$, so these functions extend by zero to $C^2$ functions on the cube. Bernstein polynomials converge in $C^2$ since their derivatives are binomial averages of scaled finite differences converging uniformly to the derivatives, with prefactors tending to one.

Both limits commute with two $t$-derivatives by the coupling in Section~1 and dominated convergence. The cube coordinates have bounded derivatives on the cone, the square root varies smoothly and $\tr W_0$ has all moments.
\end{proof}

\paragraph{Positivity.}
For every real square matrix $M$,
\begin{equation}\label{squares}
 \|M\|_{\HS}^2+2\tr(M^{[2]})
 =(\tr M)^2+\sum_{i<j}(M_{ij}-M_{ji})^2 .
\end{equation}
Thus $\M(F,G)\ge0$ if there are symmetric $P_i$ with
\begin{equation}\label{criterion}
 L_F=\sum_i P_i^{[2]},\qquad R_F\succeq\sum_i P_iUP_i,
\end{equation}
and similarly for $G$ with matrices $Q_j$. Indeed, inserting the lower bounds can only decrease the first pairing in \eqref{resp}. For any Gram representation $W=[X\ Y]^*[X\ Y]$ put $M_{ij}=XP_iCQ_jY^*$. Cauchy--Binet gives
\[
 \M(F,G)\ge\sum_{i,j}\big(\|M_{ij}\|_{\HS}^2+2\tr(M_{ij}^{[2]})\big)\ge0 .
\]
If $\operatorname{rank}C\le1$, then $C^{[2]}=0$ and $R_F,R_G\succeq0$ suffice.

Both criteria pass to convex coordinatewise nondecreasing $C^2$ compositions $f(x_1,\ldots,x_s)$. The chain rule weights each pair by $f_i=\partial_i f\ge0$, absorbed by multiplying its matrices by $\sqrt{f_i}$. The remaining Hessian term $\sum f_{ij}\,\partial x_i\otimes\partial x_j$ is a sum of squares $D\mapsto\langle P,D\rangle^2$ by convexity. Each adds $2(PUP,P^{[2]})$ by \eqref{data}. In particular we may take $\log\sum_i e^{x_i}$ or $\exp(\sum_i a_i x_i)$ with $a_i\ge0$.

\paragraph{One log determinant.}
Let $x=\log\det B_1$, $B_1=S+E^*UE$, where $S\succ0$ and $E$ has $k$ columns. Then $P=\partial x=EB_1^{-1}E^*$ and $dP=-P(dU)P$. Thus $2\partial_{ij}\partial_{kl}x=-P_{ik}P_{jl}-P_{il}P_{jk}$. Substitution in \eqref{data} gives
\begin{equation}\label{logdet}
 R_x=(\alpha-\tr(UP))P-PUP,\qquad L_x=P^{[2]}.
\end{equation}
Since $\tr(UP)=k-\tr(B_1^{-1}S)\le k$ and $P-PUP=EB_1^{-1}SB_1^{-1}E^*\succeq0$, we have $R_x\succeq PUP$ for $\alpha\ge k+2$ and $R_x\succeq0$ for $\alpha\ge k+1$. If $k=1$, then $L_x=0$, so the empty sum works in \eqref{criterion}. Thus for $C\ne0$ it suffices that every log determinant on either side satisfy
\begin{equation}\label{width}
 \alpha\ge k+\min\{2,k,\operatorname{rank}C\}.
\end{equation}
For products of nonnegative powers of sums of determinants, the coupling in Section~1 gives dominated convergence as shifts and scales approach singular limits.

\begin{proof}[Proof of Theorem~\ref{order} for $\mathcal T$]
For $\alpha\ge2$, decompose $H_i=\sum_j v_{ij}v_{ij}^*$. Each $\tr(H_iU)$ is a sum of determinants of size one. Apply the two compositions above with $x_{ij}=\log(\varepsilon+v_{ij}^*Uv_{ij})$ on each side, use Lemma~\ref{response}, and let $\varepsilon\downarrow0$.
For $1<\alpha<2$ the shape condition forces $m=q=1$. The product reduces to a constant times $U^aV^b$, so integration of joint upper tails suffices.
\end{proof}

\section{Shifted determinant products}
Caius Folkerts~\cite[Theorem~1.1]{Folkerts} proved the determinant product conjecture of Genest, Ouimet and Richards~\cite[Conjecture~1.1]{GOR} and characterized equality before we obtained our proof. He posted his proof on Zenodo on 19~November 2026. We submitted ours~\cite[Theorem~12.1]{ZhaoV7} to arXiv on 24~November 2026.

Folkerts's elegant use of block regression and eigenvalue association yields a stronger inequality throughout the nonsingular range. For any nonnegative powers, one may separate any factor from the product of the others. Even with proportional shifts, the joint moment divided by the product of the marginal moments is nondecreasing in each exponent~\cite[Proposition~4.1]{Folkerts}. He also treats overlapping compressions under rank conditions~\cite[Theorem~5.1]{Folkerts}.

Wang~\cite{Wang} used subharmonicity. See also~\cite{OG} for the Gaussian case and~\cite{GORpair} for two minors.

\begin{corollary}\label{shift}
Let $W\sim\W_p(\alpha,\Sigma)$ with $\Sigma\succeq0$ and $\alpha$ as in Section~1. For any partition take $S_i\succeq0$, $\nu_i\ge0$ and discard zero exponents. Relabel so that the remaining ranks $d_i=\operatorname{rank}\Sigma_{ii}$ satisfy $d_1\ge d_2\ge\cdots$, padding with zeros. If $d_2>0$, assume $\alpha\ge d_1+\min\{2,d_3\}$. Then
\[
 \E\prod_i\det(S_i+W_{ii})^{\nu_i}\ge\prod_i\E\det(S_i+W_{ii})^{\nu_i}.
\]
Equality holds exactly when some $S_i+\Sigma_{ii}$ is singular or all remaining cross blocks vanish.
\end{corollary}

When $d_2>0$ the bound includes $\alpha\ge p-1$ since $d_1+d_3\le p-1$. For two blocks of positive rank it requires only $\alpha\ge d_1$.

\begin{proof}
If $S_i+\Sigma_{ii}$ is singular, a common null vector lies in $\ker W_{ii}$ almost surely by \eqref{moments}, so both sides vanish. Otherwise normalize each sum to the identity by congruence, scaling both sides equally. On $\ker\Sigma_{ii}$ in these coordinates the shift is the identity and both $W$ and $\Sigma$ vanish. Deleting these directions leaves blocks of widths $d_i$ and preserves the zero pattern of cross blocks. Omit empty blocks.

If all cross blocks vanish, the transform factors. Otherwise the marginal scales are positive definite of widths at most $\alpha$, so every factor is positive almost surely.

While at least three blocks remain, set the cross block $C$ of one block with the rest to zero. We can retain a correlated pair and ensure $\operatorname{rank}C\le d_3$. Indeed, a narrowest block has width at most $d_3$. Remove it if two others are correlated. Otherwise all correlations involve it. Keep one such pair and remove any other block, which can correlate only with the narrowest. Thus every current width $k$ satisfies
\[
 k+\min\{2,k,\operatorname{rank}C\}\le d_1+\min\{2,d_3\}\le\alpha .
\]
For $C\ne0$, apply \eqref{width} and Lemma~\ref{response} to the exponential of each weighted sum of log determinants, taking limits as above. Separation cannot increase the moment. Since the removed factors have positive means, strictness for the last pair suffices.

For this pair of widths $m,q$ write $D=\det(S+U)$ and $E=\det(T+V)$, with $C\ne0$. For the residual pair $(U',V')$ put $P=\operatorname{adj}(S+U')$, $Q=\operatorname{adj}(T+V')$. The quadratic forms in \eqref{adj} have fixed means and covariance $2t^2\tr(C^*PCQ)$ by \eqref{moments}. For $0<v<1$ we have $\Sigma_{vC}\succ0$, so \eqref{transfer} up to $vC$ gives
\begin{equation}\label{strict}
 \E_{vC}[DE]-\E_{0}[DE]
 =4\alpha\int_0^v t\,\E_{\eta_{\alpha-1,t}}\tr(C^*PCQ)\,dt .
\end{equation}
The trace is nonnegative since $P,Q\succeq0$. Its expectation is continuous by weak continuity and fixed marginal moments. At zero it equals $\tr(C^*(\E P)C\,\E Q)>0$ by independence. Indeed, for each fixed unit vector $w$, $w^*Pw$ is the determinant of $S+U'$ compressed to $w^\perp$, positive almost surely since $\alpha-1\ge m-1$, with empty determinant one. Hence $\E P,\E Q\succ0$. Thus the gap increases from zero to a positive limit at $1$, where the moment is continuous.

Theorem~\ref{order} and fixed marginals give $\mathbb P_C(D>s,E>r)-\mathbb P_0(D>s,E>r)\ge0$. Its positive integral stays positive with weight $\nu\mu s^{\nu-1}r^{\mu-1}$ for all $\nu,\mu>0$.
\end{proof}

\par\medskip
\noindent\textit{AI disclosure.}
The author completed this paper with the assistance of OpenAI's GPT models.
The author takes full responsibility for the correctness of the paper.

\end{document}